\documentclass[a4paper]{amsart}

\usepackage[T2A]{fontenc}
\usepackage[utf8]{inputenc}
\usepackage[width=152mm,height=213mm]{geometry}
\usepackage{graphicx}

\usepackage{booktabs}
\usepackage{siunitx}

\usepackage{amsmath,amssymb,amsthm,mathtools}
\usepackage{hyperref}
\usepackage{url}
\usepackage{tikz}

\newtheorem{theorem}{Theorem}
\newtheorem{lemma}{Lemma}

\theoremstyle{definition}
\newtheorem{definition}{Definition}

\theoremstyle{remark}
\newtheorem{remark}{Remark}
\newtheorem{question}{Question}

\newcommand{\crv}{\operatorname{cr}^v}
\newcommand{\vb}{\operatorname{vb}}
\newcommand{\vp}{\operatorname{p}^*}

\author{Yury Belousov}
\address{Yury Belousov \\
	Leonhard Euler International Mathematical Institute in Saint Petersburg}
\email{bus99@yandex.ru}

\author{Vladimir Chernov}
\address{Vladimir Chernov \\
	Department of Mathematics, Dartmouth College}
\email{vladimir.chernov@dartmouth.edu}

\author{Andrei Malyutin}
\address{Andrei Malyutin \\
	St. Petersburg Department of Steklov Mathematical Institute of Russian Academy of Sciences}
\email{malyutin@pdmi.ras.ru}

\author{Rustam Sadykov}
\address{Rustam Sadykov \\
	Department of Mathematics, Kansas State University}
\email{sadykov@ksu.edu}

\thanks{This work was funded by the Russian Science Foundation, grant No. 25-11-00251, \href{https://rscf.ru/project/25-11-00251/}{https://rscf.ru/project/25-11-00251/}.}

\title{Arc crossing numbers and virtual bridge index}

\begin{document}
	\begin{abstract}
		Every classical two-bridge knot admits a crossing-minimal diagram consisting of two simple arcs. We show that the situation is quite different for virtual knots, even if the arcs are allowed to have virtual self-intersections. For any prescribed virtual bridge index, the minimum number of such arcs needed to form a crossing-minimal diagram can be any integer $p\ge 2$. Moreover, the cost of using fewer arcs, measured in additional classical crossings, can be made arbitrarily large at every step from $p$ down to $2$. We also give a sharp upper bound for $p$ in terms of the crossing number.
	\end{abstract}


	\maketitle

	\section{Introduction}
\begin{figure}[htbp]
		\centering
		\begingroup
		\definecolor{kaRed}{HTML}{B33340}
		\definecolor{kaBlue}{HTML}{1B66A0}
		\definecolor{kaGreen}{HTML}{31854A}
		\begin{tikzpicture}[x=1mm,y=1mm,line width=1.65pt,line cap=round,line join=round, scale = 0.75]
			\newcommand{\kaStrand}[3]{%
				\begin{scope}[even odd rule]
					\clip (-33,-29) rectangle (33,29)
					\foreach \p in {#3}{\p circle (1.4mm)};
					\draw[#1] #2;
			\end{scope}}
			\def\kaStart{(-12,-9)
				.. controls (-4,-8.26) and (6,-7.5) .. (6,-13)
				.. controls (6,-28) and (-22,-31) .. (-22,-14)
				.. controls (-22,-5.5) and (-12,-1.5) .. (-5,2.2)
				.. controls (2,5.9) and (7,15.5) .. (16,16)}
			\def\kaCrown{
				.. controls (-10,7.5) and (-18.6,7.8) .. (-16.4,13.5)
				.. controls (-13.8,20.25) and (-8,26) .. (-2,26)}
			\def\kaBend{
				.. controls (12.5,-9) and (10.2,-14) .. (6,-14)
				.. controls (-1.9,-14) and (-2.4,-4.5) .. (9,0.4)}
			\def\kaOutside{
				.. controls (16,3.41) and (23.8,3.6) .. (23,-8)
				.. controls (22.1,-21.05) and (18,-26.8) .. (7,-26)
				.. controls (-2.8,-25.29) and (-5,-18.2) .. (-6.3,-8)
				.. controls (-7.6,2.2) and (-8.8,16) .. (-16,16)
				.. controls (-30,16) and (-37,-11.3) .. (-12,-9)}
			\newcommand{\kaMarks}[2]{%
				\foreach \p in {#1}{\draw[black!82,line width=.65pt] \p circle[radius=1.3mm];}
				\foreach \p/\angle in {#2}{\draw[line width=1pt]
					\p ++(\angle:-1mm) -- ++(\angle:2mm);}}
			\begin{scope}[xshift=-63mm]
				\kaStrand{kaRed}{\kaStart
					.. controls (26,16.55) and (35,2) .. (24,-8)
					.. controls (14.1,-17) and (4.5,6.05) .. (0,6.5)
					\kaCrown .. controls (9.5,26) and (14,12) .. (13,-2)}
				{(-0.49,-23.3),(-20.37,-8.47),(-7.48,0.92),(-8.83,7.44)}
				\kaStrand{black}{(13,-2) \kaBend \kaOutside}
				{(12.32,-6.69),(0.26,-8.69),(6.92,-0.61),(13.14,1.78),(22.94,-8.85),(-6.23,-8.56)}
				\kaMarks{(-15.29,15.95),(0.53,6.36),(11.17,14.79),(5.96,-14)}
				{(-12,-9)/95.3,(13,-2)/-4.1}
				\node[font=\small] at (0,-32) {(a) 2-arc diagram};
			\end{scope}
			\begin{scope}[xshift=2mm]
				\kaStrand{kaRed}{\kaStart
					.. controls (33,16.94) and (30.5,3.45) .. (0,6.5)
					\kaCrown .. controls (5.93,26) and (10.54,19.33) .. (12.3,10.6)}
				{(-0.49,-23.3),(-20.37,-8.47),(-7.48,0.92),(-8.83,7.44)}
				\kaStrand{kaBlue}{(12.3,10.6) .. controls (13.09,6.68) and (13.31,2.34) .. (13,-2)
					\kaBend}{(12.94,6.21),(0.26,-8.69)}
				\kaStrand{black}{(9,.4) \kaOutside}{(13.14,1.78),(-6.23,-8.56)}
				\kaMarks{(-15.29,15.95),(0.62,6.44),(11.17,14.79),(5.96,-14)}
				{(-12,-9)/95.3,(12.3,10.6)/11.4,(9,0.4)/113.3}
				\node[font=\small] at (0,-32) {(b) 3-arc diagram};
			\end{scope}
			\begin{scope}[xshift=63mm]
				\kaStrand{kaGreen}{(-12,-9)
					.. controls (-4,-8.26) and (6,-7.5) .. (6,-13)
					.. controls (6,-19.6) and (2.76,-22.24) .. (0.17,-20.49)}{}
				\kaStrand{kaRed}{(0.17,-20.49)
					.. controls (-1.56,-19.32) and (-3,-16.2) .. (-3,-11)
					.. controls (-3,5) and (3,15.3) .. (16,16)
					.. controls (33,16.94) and (30.5,3.45) .. (0,6.5)
					\kaCrown .. controls (5.93,26) and (10.54,19.33) .. (12.3,10.6)}
				{(-2.95,-8.49),(-8.83,7.44)}
				\kaStrand{kaBlue}{(12.3,10.6) .. controls (13.09,6.68) and (13.31,2.34) .. (13,-2)
					\kaBend}{(12.94,6.21),(0.26,-8.69)}
				\kaStrand{black}{(9,.4) \kaOutside}{(13.14,1.78),(-6.23,-8.56)}
				\kaMarks{(-15.29,15.95),(0.55,6.45),(11.04,15.18),(5.97,-14)}
				{(-12,-9)/95.3,(0.17,-20.49)/56,(12.3,10.6)/11.4,(9,0.4)/113.3}
				\node[font=\small] at (0,-32) {(c) 4-arc diagram};
			\end{scope}
		\end{tikzpicture}
		\endgroup
		\caption{Examples of 2-arc, 3-arc, and 4-arc diagrams of a virtual knot $K$. One can check via direct enumeration of virtual knot diagrams that $\vp(K)=4$, $\crv_2(K)=10$, $\crv_3(K)=8$, and $\crv_4(K)=\crv(K)=6$.}
		\label{fig:k-arc-example}
	\end{figure}
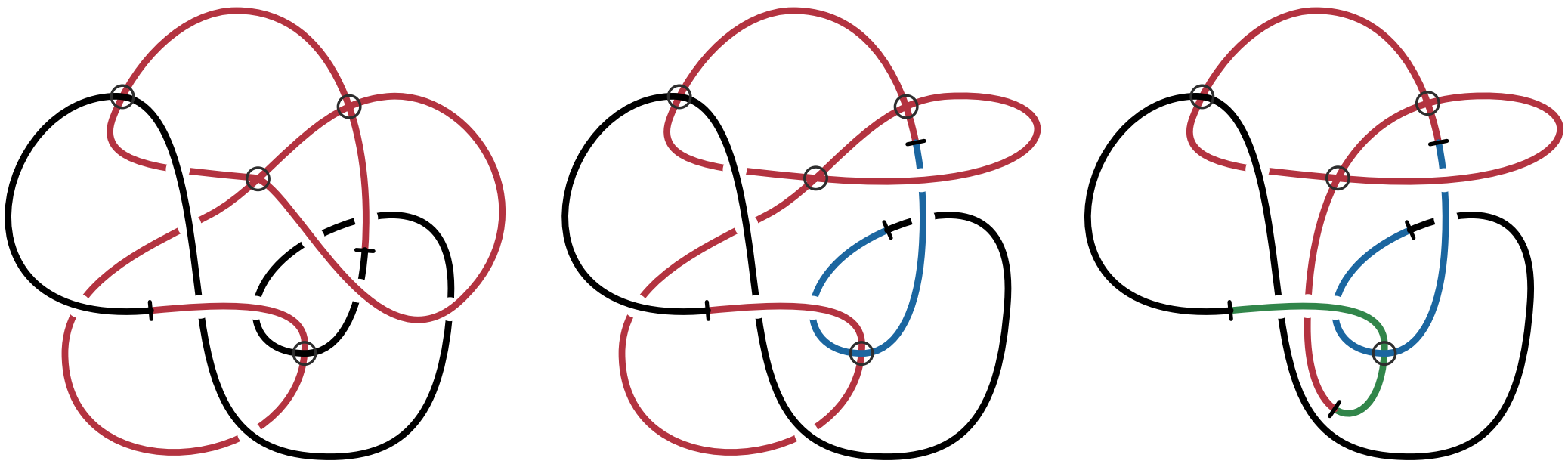

	For a virtual knot $K$ and a natural number $k\geq 2$, define a \emph{$k$-arc diagram} of $K$ as a virtual knot diagram that can be decomposed into $k$ smooth arcs such that each arc has only virtual self-intersections (see the examples in Fig.~\ref{fig:k-arc-example}). Then the \emph{virtual $k$-arc crossing number} (denoted by $\crv_k(K)$) is the minimal number of classical crossings among all $k$-arc diagrams of $K$. The sequence $\{\crv_k(K)\}_{k\geq 2}$ is non-increasing and stabilizes at the crossing number of $K$, which we denote by $\crv(K)$. The minimal $k$ such that $\crv_k(K) = \crv(K)$ is called the \emph{curliness}\footnote{The term curliness was previously used by Kauffman~\cite[pp.~95--100]{Kauffman1983FormalKnot} in a different sense. To the best of the authors' knowledge, the invariant he considered is now more commonly referred to as the \emph{rotation number} or the \emph{Whitney degree} (see, e.g.,~\cite{Jaeger1989CompositionProducts, Erickson2013GenericRegular}).} of $K$ and is denoted by $\vp(K)$. These invariants were initially defined in~\cite{Belousov2020SemimeanderCrossingNumber} for classical knots and later generalized in~\cite{BCMS2026MeanderDiagramsVirtualKnots} to virtual ones.

	It is known that each classical two-bridge knot has curliness\footnote{The $k$-arc crossing numbers and curliness were originally defined for classical knots using only classical diagrams. Allowing virtual diagrams does not change the values of these invariants, as follows from~\cite[Theorem 4]{BCMS2026MeanderDiagramsVirtualKnots}.} two (see~\cite[Theorem 4]{BM2020MeanderDiagramsSpatialGraphs}). The question of whether the same holds for virtual knots was asked in~\cite{BCMS2026MeanderDiagramsVirtualKnots}. In the present paper, we answer this question by showing that the virtual bridge index\footnote{Recall that for a virtual knot $K$, the \emph{virtual bridge index} $\vb(K)$ is the minimal number of overbridges among all diagrams of $K$, where an overbridge is an arc between consecutive underpasses containing at least one overpass (see~\cite[Section 2]{BG2015BridgeNumbersVirtualWeldedKnots}). We set $\vb(\mathrm{unknot})=1$.} and curliness are independent in the following sense:
	\begin{theorem}\label{thm:independent-bridge-p}
		For each triple of natural numbers $b\geq 1$, $p \geq 2$, and $D>0$, there exists a virtual knot $K$ such that
		$$
		\vb(K)=b, \qquad \vp(K)=p, \qquad \crv_k(K)-\crv_{k+1}(K) \geq D \quad (2\leq k<p).
		$$
	\end{theorem}
	We also prove an upper bound for the curliness in terms of the crossing number and show that this bound is sharp for every value of the virtual bridge index.

	\begin{theorem}\label{thm:p-crossing-sharp}
		For each virtual knot $K$, we have
		$$
		\vp(K) \leq \max\left\{2,\left\lfloor\frac{2\crv(K)}{3}\right\rfloor\right\}.
		$$
	\end{theorem}

	Recall that a \emph{surface shadow} is a generic immersion of a circle into a closed oriented surface, and its \emph{resolution} is a diagram of a virtual knot on this surface obtained by assigning over/under information at each double point.

	\begin{theorem}\label{thm:shadow-resolution}
		For each integer $m \geq 1$, there is a surface shadow $J_m$ such that for each integer $1\leq b\leq m+1$, there exists a resolution $J_{m,b}$ of $J_m$ representing a virtual knot $K_{m,b}$ such that
		$$
		\vp(K_{m,b})=4m,\qquad \crv(K_{m,b})=6m,\qquad \vb(K_{m,b})=b.
		$$
	\end{theorem}

	Our proofs are constructive. The key idea behind Theorem~\ref{thm:independent-bridge-p} and Theorem~\ref{thm:shadow-resolution} is to use irreducibly odd chord diagrams (see Definition~\ref{def:irreducibly-odd}). For any resolution of such a chord diagram, the crossing number and the curliness of the resulting virtual knot are simply the number of chords and the arc number of the diagram, respectively. The challenge is to construct such diagrams with additional combinatorial properties that allow us to control the $k$-arc crossing numbers and to prescribe the virtual bridge index by a suitable choice of resolution.

	\subsection*{Use of AI}
	The first example giving a negative answer to the question posed in~\cite{BCMS2026MeanderDiagramsVirtualKnots} was found by GPT-6 Astra. We also used AI to improve the exposition.

	\section{Chord diagrams and arc decompositions}\label{sec:chord-diagrams}

	In this section, we recall the chord diagram approach to virtual knots and introduce two technical lemmas needed for the proofs of the main theorems.

	\begin{definition}
		A \emph{chord diagram} is a circle with a finite collection of chords whose endpoints are pairwise distinct, considered up to homeomorphisms of the circle. Two chords are called \emph{linked} if their endpoints alternate along the circle. A chord is called \emph{odd} if it is linked with an odd number of other chords.
	\end{definition}

	\begin{definition}
		The chord diagram of a virtual knot diagram $D$ is obtained by choosing a parametrization of $D$ and joining the two preimages of each classical crossing on the parameter circle (virtual crossings are ignored). To obtain a \emph{Gauss diagram}, orient the parameter circle, direct each chord from the overpass to the underpass, and assign to it the sign of the corresponding crossing.
	\end{definition}

	Recall that every Gauss diagram represents a virtual knot and virtual knots may be thought of as Gauss diagrams modulo Reidemeister moves (see~\cite{Kauffman1999VirtualKnotTheory}).

	\begin{definition}
		A \emph{resolution} of a chord diagram is a Gauss diagram obtained by choosing an orientation of its circle and assigning arrows and signs to its chords; we also use this term for a virtual knot diagram represented by this Gauss diagram.
	\end{definition}

	A chord diagram of a surface shadow is defined by joining the two preimages of every double point on the parameter circle. Thus, assigning over/under information to a surface shadow gives a resolution of its chord diagram.

	\begin{definition}
		Let $G$ be a chord diagram with a non-empty set of chords. Define its \emph{arc number} $a(G)$ as the minimal number of distinct points outside the chord endpoints that divide the circle into arcs, none of which contains both endpoints of a chord.
	\end{definition}

	Thus a virtual knot diagram with at least one classical crossing is a $k$-arc diagram if and only if its chord diagram has arc number at most $k$.
	The arc numbers of chord diagrams were studied in~\cite{Taniyama2010CircleImmersionsTwoArcEmbeddings, Hagge2011ArcNumbersGaussDiagrams}.

	\begin{definition}
		For a chord diagram $G$ with a non-empty set of chords and for an integer $k\geq 2$, an \emph{admissible $k$-coloring} of $G$ is an assignment of at most $k$ colors to its chord endpoints such that the endpoints of each chord have different colors. For such a coloring $\chi$, let $T_k(\chi)$ be the number of color changes in one traversal of the circle, including the transition from the last endpoint back to the first. Set
		$$
		t_k(G):=\min_{\chi}T_k(\chi),
		$$
		where the minimum is taken over all admissible $k$-colorings.
	\end{definition}

	\begin{figure}[htbp]
		\centering
		\begin{tikzpicture}[font=\small,line cap=round,line join=round, scale = 1.25]
			\begin{scope}
				\foreach \i in {0,2,...,8}
				\draw[black!80,line width=0.8pt]
				({90-36*\i}:1.15) -- ({90-36*(\i+3)}:1.15);
				\draw[line width=1pt] (0,0) circle (1.15);
				\foreach \start/\finish in {72/-36,-108/-180}
				\draw[red!80!black,line width=1pt] (\start:1.15)
				arc[start angle=\start,end angle=\finish,radius=1.15];
				\foreach \i in {0,...,9}
				\draw[fill=black,draw=none] ({90-36*\i}:1.15) circle (1.4pt);
				\foreach \angle in {72,324,252,180}
				\draw[line width=1pt] (\angle:1.09) -- (\angle:1.23);
				\draw (0,-1.6) node {$t_2=4>2$};
			\end{scope}
			\begin{scope}[xshift=3.9cm]
				\foreach \i in {0,2,...,12}
				\draw[black!80,line width=0.8pt]
				({90-180*\i/7}:1.15) -- ({90-180*(\i+3)/7}:1.15);
				\draw[line width=1pt] (0,0) circle (1.15);
				\foreach \start/\finish in {77.143/0,-77.143/-180}
				\draw[red!80!black,line width=1pt] (\start:1.15)
				arc[start angle=\start,end angle=\finish,radius=1.15];
				\foreach \i in {0,...,13}
				\draw[fill=black,draw=none] ({90-180*\i/7}:1.15) circle (1.4pt);
				\foreach \angle in {77.143,0,282.857,180}
				\draw[line width=1pt] (\angle:1.09) -- (\angle:1.23);
				\draw (0,-1.6) node {$t_2=4>2$};
			\end{scope}
			\begin{scope}[xshift=7.8cm]
				\foreach \i in {0,2,...,16}
				\draw[black!80,line width=0.8pt]
				({90-20*\i}:1.15) -- ({90-20*(\i+3)}:1.15);
				\draw[line width=1pt] (0,0) circle (1.15);
				\foreach \start/\finish in {80/20,-40/-100,-160/-220}
				\draw[red!80!black,line width=1pt] (\start:1.15)
				arc[start angle=\start,end angle=\finish,radius=1.15];
				\foreach \i in {0,...,17}
				\draw[fill=black,draw=none] ({90-20*\i}:1.15) circle (1.4pt);
				\foreach \angle in {80,20,320,260,200,140}
				\draw[line width=1pt] (\angle:1.09) -- (\angle:1.23);
				\draw (0,-1.6) node {$t_2=6>2$};
			\end{scope}
		\end{tikzpicture}
		\caption{Three chord diagrams with $t_2>2$. Red and black circle arcs represent the two colors, and radial marks indicate color changes.}
		\label{fig:t-k-geq-k}
	\end{figure}
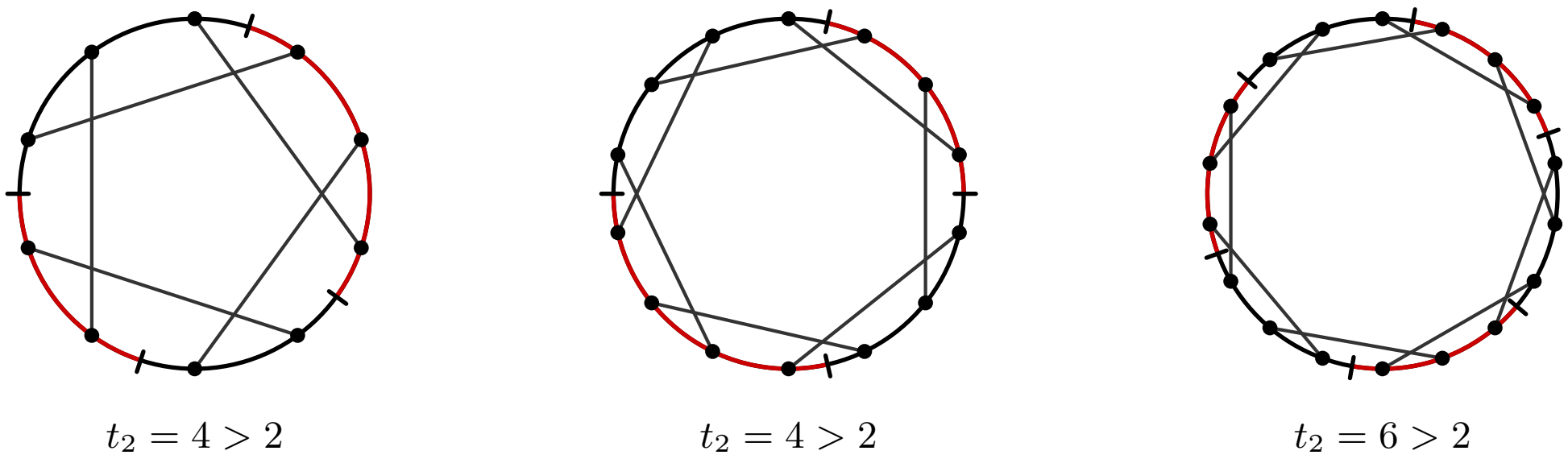

	In particular, for a chord diagram $G$ with $a(G) = k$, we have $t_k(G) = k$. In general, $t_k(G) \geq a(G)$, and $t_k(G)$ may be greater than $k$ (see examples in Fig.~\ref{fig:t-k-geq-k}).

	\begin{definition}
		The \emph{free Reidemeister moves} are the usual Reidemeister moves on chord diagrams, with all arrows and signs forgotten. A \emph{free knot} is an equivalence class of chord diagrams under these moves.
	\end{definition}

	\begin{definition}
		A \emph{smoothing} of a chord diagram $G$ is a chord diagram obtained from $G$ by deleting some chords, cutting the circle at their endpoints, and reconnecting the resulting ends so that each end at one endpoint of a deleted chord is joined to an end at its other endpoint.
	\end{definition}

\begin{figure}[htbp]
		\centering
		\begin{tikzpicture}[font=\small,line cap=round,line join=round,scale=1.15]
			\begin{scope}
				\foreach \i in {0,4,6,8,10,12}
				\draw[black!80,line width=0.8pt]
				({90-180*\i/7}:1.25) -- ({90-180*(\i+3)/7}:1.25);
				\draw[dashed,line width=1pt] (38.571:1.25) -- (321.429:1.25);
				\draw[line width=1pt] (0,0) circle (1.25);
				\foreach \start/\finish in {77.143/0,-77.143/-180}
				\draw[black,line width=1pt] (\start:1.25)
				arc[start angle=\start,end angle=\finish,radius=1.25];
				\foreach \i in {0,...,13}{
					\draw[fill=black,draw=none] ({90-180*\i/7}:1.25) circle (1.4pt);
					\draw ({90-180*\i/7}:1.52) node[font=\scriptsize] {$\i$};
				}
				\foreach \angle in {38.571,321.429}
				\draw[fill=white,line width=0.8pt] (\angle:1.25) circle (1.7pt);
			\end{scope}
			\draw[->,line width=0.8pt] (1.85,0) -- (3.85,0)
			node[midway,above] {smoothing};
			\begin{scope}[xshift=5.7cm]
				\foreach \i in {0,2,...,10}
				\draw[black!80,line width=0.8pt]
				({90-30*\i}:1.25) -- ({90-30*(\i+3)}:1.25);
				\draw[line width=1pt] (0,0) circle (1.25);
				\foreach \start/\finish in {75/45,15/-15,-45/-165}
				\draw[black,line width=1pt] (\start:1.25)
				arc[start angle=\start,end angle=\finish,radius=1.25];
				\foreach \i in {0,...,11}
				\draw[fill=black,draw=none] ({90-30*\i}:1.25) circle (1.4pt);
				\foreach \i/\j in {0/0,1/1,2/4,3/3,4/6,5/7,6/8,7/9,8/10,9/11,10/12,11/13}
				\draw ({90-30*\i}:1.52) node[font=\scriptsize] {$\j$};
			\end{scope}
		\end{tikzpicture}
		\caption{An example of a smoothing. The dashed chord is removed, and the order of endpoints $3$ and $4$ is reversed.}
		\label{fig:smoothing}
	\end{figure}
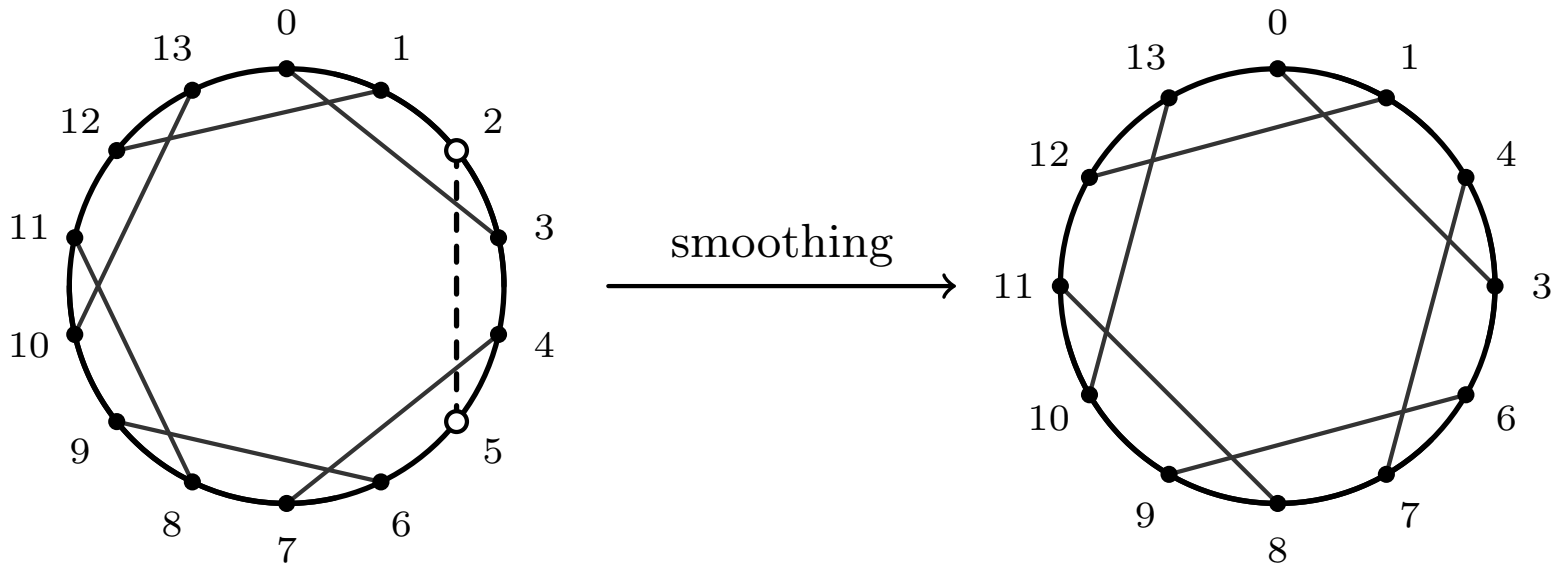

	An example of smoothing is shown in Fig.~\ref{fig:smoothing}.

	\begin{definition}\label{def:irreducibly-odd}
		A chord diagram is called \emph{irreducibly odd} if (i) all its chords are odd, and (ii) the number of chords cannot be decreased by a free second Reidemeister move.
	\end{definition}

	\begin{lemma}\label{lem:certificate-for-resolution}
		Let $G$ be an irreducibly odd chord diagram with $n>0$ chords. Then for each $k\geq 2$, every virtual knot $K$ represented by a resolution of $G$ satisfies
		$$
		\crv(K)=n,\qquad \vp(K)=a(G),\qquad \crv_k(K)-n\ge\max\left\{0,\left\lceil\frac{t_k(G)-k}{2}\right\rceil\right\}.
		$$
	\end{lemma}

	\begin{proof}
		Let $D$ be a diagram of $K$ with $m$ classical crossings, and let $H$ be its chord diagram. The diagrams $H$ and $G$ represent the same free knot. By the parity bracket theorem and the uniqueness of reduction by decreasing free second Reidemeister moves (see~\cite[Section 3.3, Theorem 1 and Lemma 1]{KM2015GraphicalConstructions}), $G$ can be obtained from $H$ by smoothing some chords and then applying decreasing free second Reidemeister moves.

		Suppose that $r$ chords are smoothed and $q$ free second Reidemeister moves are applied. Then
		$$
		m-r-2q=n.
		$$
		Hence $m\geq n$. The resolution of $G$ representing $K$ has $n$ classical crossings, so $\crv(K)=n$. If $m=n$, then $r=q=0$ and $H=G$. Thus every crossing-minimal diagram of $K$ has the same chord diagram $G$, which gives $\vp(K)=a(G)$.

		Now assume that $D$ is a $k$-arc diagram. Color the endpoints of $H$ by the arcs containing them. This gives an admissible $k$-coloring with at most $k$ color changes. Smoothing $r$ chords cuts the circle at $2r$ endpoints and reconnects the remaining parts, possibly reversing some of them. Reversing a portion preserves its internal color changes, while the reconnections add at most $2r$ new color changes. Decreasing free second Reidemeister moves only delete endpoints and therefore do not increase the number of color changes. The surviving endpoints keep their colors, giving an admissible coloring of $G$. Hence
		$$
		t_k(G)\leq k+2r\leq k+2(m-n).
		$$
		Choosing $D$ with $m=\crv_k(K)$ proves the last assertion.
	\end{proof}

	\begin{lemma}\label{lem:chord-diagram-8d}
		For each chord diagram $H$ with $d\geq 1$ chords, there exists a chord diagram $G$ with $8d$ chords such that
		\begin{enumerate}
			\item \label{lem:case-irreducible-odd} $G$ is irreducibly odd;
			\item \label{lem:case-arc-number}$a(G)=a(H)$;
			\item \label{lem:case-color-change} $t_k(G)=t_k(H)$ for each $k \geq 2$;
			\item \label{lem:case-resolutions}for each $1\leq b\leq d+1$, there exists a resolution of $G$ representing a virtual knot $K_b$ with $\vb(K_b)=b$.
		\end{enumerate}
	\end{lemma}
	\begin{proof}
		Replace each chord of $H$ by the eight chords shown in Fig.~\ref{fig:1-to-8-chords}. To describe this substitution, choose an orientation and a \emph{base point} on the circle of $H$, away from the chord endpoints. Reading the chord labels from the base point gives a \emph{Gauss word} \(W(H)\) in which every letter occurs exactly twice. Replace the first occurrence of each letter $\alpha$ by the subword $\alpha_1\alpha_2\alpha_3\alpha_4\alpha_5\alpha_6\alpha_7\alpha_8$ and the second occurrence by the subword $\alpha_1\alpha_4\alpha_7\alpha_2\alpha_5\alpha_8\alpha_3\alpha_6$. We call these subwords the first and second \emph{substitution octets} corresponding to $\alpha$, respectively. The resulting word $W(G)$ defines a chord diagram $G$ with $8d$ chords.

		\begin{figure}[htbp]
			\centering
			\begin{tikzpicture}[font=\small,line cap=round,line join=round,scale=1.1]
				\begin{scope}
					\draw[->,line width=1pt]
					(138:1.6) arc[start angle=138,end angle=42,radius=1.6];
					\draw[->,line width=1pt]
					(-42:1.6) arc[start angle=-42,end angle=-138,radius=1.6];
					\draw[black!80,line width=0.8pt] (90:1.6) -- (-90:1.6)
					node[midway,left=3pt] {$\alpha$};
					\foreach \angle in {90,-90}
					\draw[fill=black,draw=none] (\angle:1.6) circle (1.4pt);
				\end{scope}
				\draw[->,line width=0.8pt] (1.85,0) -- (3.15,0);
				\begin{scope}[xshift=5cm]
					\draw[->,line width=1pt]
					(138:1.6) arc[start angle=138,end angle=42,radius=1.6];
					\draw[->,line width=1pt]
					(-42:1.6) arc[start angle=-42,end angle=-138,radius=1.6];
					\foreach \i/\j in {1/1,2/4,3/7,4/2,5/5,6/8,7/3,8/6}{
						\draw[black!80,line width=0.8pt]
						({140.4-11.2*\j}:1.6) -- ({-39.6-11.2*\i}:1.6);
						\draw[fill=black,draw=none]
						({140.4-11.2*\j}:1.6) circle (1.4pt);
						\draw[fill=black,draw=none]
						({-39.6-11.2*\i}:1.6) circle (1.4pt);
						\draw ({140.4-11.2*\j}:1.83) node {$\alpha_\j$};
						\draw ({-39.6-11.2*\i}:1.83) node {$\alpha_\j$};
					}
				\end{scope}
			\end{tikzpicture}
			\caption{Replacing the chord $\alpha$ by the chords $\alpha_1,\ldots,\alpha_8$.}
			\label{fig:1-to-8-chords}
		\end{figure}
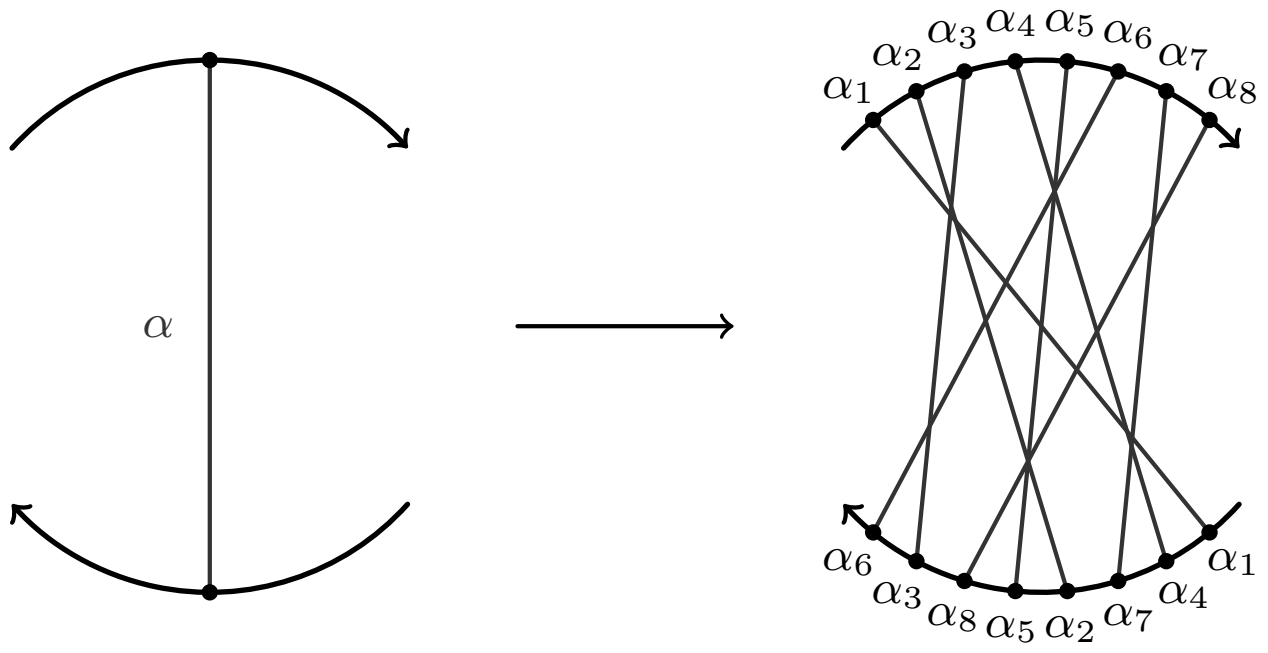

		\smallskip \noindent\emph{Oddness and irreducibility.}
		In both substitution octets, letters with odd indices occupy odd positions, and letters with even indices occupy even positions. Since each octet has even length, the two occurrences of every letter in $W(G)$ occupy positions of the same parity. Thus the number of endpoints between them is odd. A linked chord contributes one endpoint to this number, while an unlinked chord contributes zero or two. Hence every chord of $G$ is odd.

		Notice that the number of chords in $G$ can be decreased by a free second Reidemeister move precisely when the same unordered pair of distinct letters in its Gauss word occurs at two disjoint pairs of cyclically consecutive positions.
		For each chord $\alpha$ in $H$ and each $i=1,2,\dots,7$, the letters $\alpha_i$ and $\alpha_{i+1}$ are consecutive in the first substitution octet corresponding to $\alpha$, but not in the second. Hence no unordered pair of letters occurs twice within substitution octets.

		It remains to consider pairs of consecutive letters at the boundaries between substitution octets. Each such pair is of the form $\{\alpha_1,\beta_6\}$ or $\{\alpha_1,\beta_8\}$, where $\alpha$ and $\beta$ are not necessarily distinct chords of $H$. None of these pairs occurs within a substitution octet. Moreover, each such pair can occur at most once at a substitution octet boundary, since each of the letters $\beta_6$ and $\beta_8$ occurs as the last letter of exactly one substitution octet. Thus no decreasing free second Reidemeister move is possible, and hence $G$ is irreducibly odd.

		\smallskip \noindent\emph{Preservation of the arc number and color changes.}
		Deleting all the chords of $G$ except for the chords $\alpha_1$ corresponding to the chords $\alpha$ in $H$ yields a chord diagram equivalent to $H$. Since deleting chords cannot increase either the arc number or $t_k$, we have $a(H)\leq a(G)$ and $t_k(H)\leq t_k(G)$ for $k \geq 2$.

		Conversely, consider a collection of $a(H)$ cut points on the circle of $H$ realizing its arc number. Place the corresponding cut points on the circle of $G$ at the boundaries between the respective substitution octets. Since the endpoints of each chord $\alpha$ in $H$ belong to different arcs, so do the endpoints of each of the chords $\alpha_i$, $i=1,2,\dots,8$, in $G$. Thus $a(G)\leq a(H)$, and hence $a(G)=a(H)$.

		Analogously, consider an admissible coloring of the chord endpoints of $H$ realizing $t_k(H)$. Color all eight chord endpoints in each substitution octet of \(G\) with the color of the corresponding chord endpoint in \(H\). Since the endpoints of each chord $\alpha$ in $H$ have different colors, so do the endpoints of each of the chords $\alpha_i$, $i=1,2,\dots,8$, in $G$. Moreover, no additional color changes occur. Thus $t_k(G)\leq t_k(H)$, and hence $t_k(G)=t_k(H)$.

		\smallskip \noindent\emph{Resolutions with a prescribed virtual bridge index.}
		Fix $1\leq b\leq d+1$ and mark $b-1$ chords of $H$. Resolve $G$ so that the first occurrence of each letter in $W(G)$ is an overpass, except for the letters $\alpha_2$ and $\alpha_7$ corresponding to marked chords $\alpha$ in $H$, whose second occurrences are overpasses. Choose the crossing signs arbitrarily. Denote the resulting virtual knot by $K_b$ and its diagram by $D_b$ (see Fig.~\ref{fig:example-for-lemma-2}).

		\begin{figure}[htbp]
			\centering
			\begingroup
			\definecolor{exampleRed}{HTML}{B33340}
			\begin{tikzpicture}[font=\small,line cap=round,line join=round, rounded corners]
				\begin{scope}[xshift=3cm]
					\draw[black!80,line width=.8pt] (90:1.6) -- (-90:1.6);
					\draw[black!80,line width=.8pt] (0:1.6) -- (180:1.6);
					\draw[exampleRed,line width=1pt] (135:1.6)
					arc[start angle=135,end angle=-45,radius=1.6];
					\draw[line width=1pt] (-45:1.6)
					arc[start angle=-45,end angle=-225,radius=1.6];
					\draw[exampleRed,->,line width=.8pt] (65:1.6)
					arc[start angle=65,end angle=45,radius=1.6];
					\foreach \angle/\letter in {90/\alpha,0/\beta,-90/\alpha,180/\beta}{
						\draw[fill=black,draw=none] (\angle:1.6) circle (1.4pt);
						\draw (\angle:1.85) node {$\letter$};
					}
					\foreach \angle in {135,-45}
					\draw[line width=1pt] (\angle:1.54) -- (\angle:1.68);
					\draw (0,-2.4) node {(a) $H$};
				\end{scope}
				\draw[->,line width=.8pt] (5.3,0) -- (6.7,0);
				\begin{scope}[xshift=9cm]
					\foreach \shift/\letter in {0/\alpha,90/\beta}
					\foreach \i/\j in {1/1,2/4,3/7,4/2,5/5,6/8,7/3,8/6}{
						\draw[black,line width=.65pt]
						({140.625-11.25*\j-\shift}:1.6) --
						({-39.375-11.25*\i-\shift}:1.6);
						\draw ({140.625-11.25*\j-\shift}:1.85)
						node[font=\scriptsize] {$\letter_\j$};
						\draw ({-39.375-11.25*\i-\shift}:1.85)
						node[font=\scriptsize] {$\letter_\j$};
					}
					\draw[exampleRed,line width=1pt] (135:1.6)
					arc[start angle=135,end angle=-45,radius=1.6];
					\draw[line width=1pt] (-45:1.6)
					arc[start angle=-45,end angle=-225,radius=1.6];
					\draw[exampleRed,->,line width=.6pt] (50:1.6)
					arc[start angle=50,end angle=45,radius=1.6];
					\foreach \i in {0,...,31}
					\draw[fill=black,draw=none] ({129.375-11.25*\i}:1.6)
					circle (1.4pt);
					\foreach \angle in {135,-45}
					\draw[line width=1pt] (\angle:1.54) -- (\angle:1.68);
					\draw (0,-2.4) node {(b) $G$};
				\end{scope}
				\begin{scope}[x=7mm,y=4mm,yshift=-4.1cm,line width=1.65pt]
					\begin{scope}[even odd rule]
						\clip (-.5,-8.5) rectangle (17.5,3)
						\foreach \i in {1,3,4,5,6,8,9,10,11,12,13,14,15,16}{(\i,0) circle[radius=1.05mm]};
						\draw (16.6,0) -- (17,0)
						arc[start angle=0,end angle=-180,x radius=56mm,y radius=32mm];
						\draw (14,0)
						arc[start angle=0,end angle=-180,x radius=49mm,y radius=18mm] -- (.4,0);
						\foreach \a/\start/\finish/\r in {
							1/180/0/1.5,4/180/360/1.5,7/0/180/2.5,
							2/180/360/1.5,5/180/0/1.5,8/0/-180/2.5,
							3/180/0/1.5,6/180/360/1.5,9/180/0/1.5,
							12/180/360/1.5,15/0/180/2.5,10/180/360/1.5,
							13/180/0/1.5,16/0/-180/2.5,11/180/0/1.5}
						\draw (\a,0) arc[start angle=\start,end angle=\finish,
						x radius={\r*7mm},y radius={\r*4mm}];
					\end{scope}
					\begin{scope}[even odd rule]
						\clip (-.5,-8.5) rectangle (17.5,3)
						\foreach \i in {2,7}{(\i,0) circle[radius=1.05mm]};
						\draw[exampleRed] (.4,0) -- (16.6,0);
					\end{scope}
					\draw[exampleRed,->,line width=1pt] (8.2,0) -- (8.7,0);
					\foreach \p in {
						(1.499878,-2.783553),(2.5,1.5),(3.5,1.118034),
						(4.5,-1.118034),(6.5,-1.118034),(6.5,1.5),
						(3.5,-1.5),(5.5,1.118034),(7.5,-1.5),
						(10.5,1.5),(11.5,1.118034),(12.5,-1.118034),
						(13.601554,-1.496558),(14.5,1.5),(11.5,-1.5),
						(13.5,1.118034),(12.895762,-2.425880)}
					\draw[black!82,line width=.65pt] \p circle[radius=1mm];
					\foreach \x in {.4,16.6}
					\draw[line width=1pt] (\x,0) ++(0,-.7mm) -- ++(0,1.4mm);
					\foreach \i/\offset in {1/-.25,2/-.25,3/-.25,4/.25,
						5/-.25,6/.25,7/.25,8/.25}{
						\draw ({\i+\offset},.7) node[font=\footnotesize] {$\alpha_\i$};
						\draw ({\i+8+\offset},.7) node[font=\footnotesize] {$\beta_\i$};
					}
					\draw (8.5,-8.9) node {(c) $D_2$};
				\end{scope}
			\end{tikzpicture}
			\endgroup
			\caption{The eight-chord substitution applied to a chord diagram with two linked chords: (a) the initial chord diagram $H$; (b) the resulting chord diagram $G$; (c) the resolution $D_2$, with $\vb(K_2)=2$. Here $\alpha$ is the marked chord.}
			\label{fig:example-for-lemma-2}
		\end{figure}
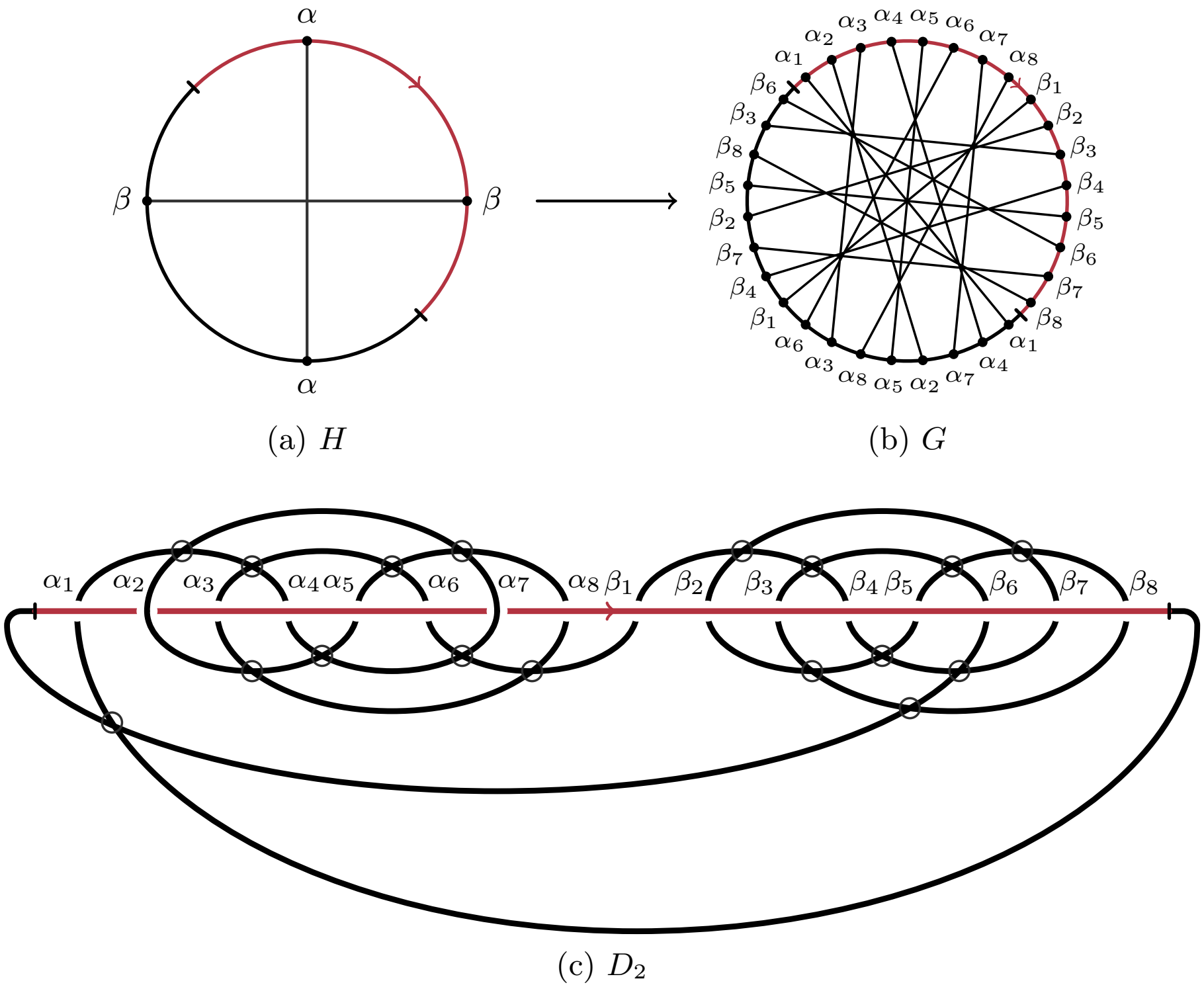

		To show that $\vb(K_b)\leq b$, we use the following marking procedure. A \emph{strand} is an arc between consecutive underpasses. A \emph{marking move} marks an unmarked understrand at a classical crossing provided that both the overstrand and the other understrand are already marked. By a theorem of Pongtanapaisan~\cite[Theorem 3.3]{Pongtanapaisan2019WirtingerNumbersVirtualLinks}, if all strands of a diagram of a virtual knot $K$ can be marked by these moves starting from $s$ marked strands, then $\vb(K)\leq s$.

		Mark the strand of $D_b$ containing the image of the base point and, for each marked chord $\alpha$ of $H$, the strand containing the second occurrences of $\alpha_7$ and $\alpha_2$. Now traverse the diagram from the base point. The only underpasses in a first substitution octet are $\alpha_2$ and $\alpha_7$ for marked chords $\alpha$. For each such $\alpha$, both overpasses lie on the strand initially marked for $\alpha$. At every underpass in a second substitution octet, the overpass lies in the corresponding first octet, which has already been traversed. Thus all strands can be marked successively, starting with $b$ marked strands, and hence $\vb(K_b)\leq b$.

		To show that $\vb(K_b)\geq b$, consider \emph{Fox colorings} of $D_b$ over $\mathbb{F}_3$. Such a coloring assigns colors to strands so that $x+z=2y$ at each classical crossing, where $y$ is the overstrand color and $x,z$ are the understrand colors. The number of such colorings is an invariant of the virtual knot (see~\cite[Section 4.1]{Pongtanapaisan2019WirtingerNumbersVirtualLinks}).

		Assign a common color $u\in\mathbb{F}_3$ to the strands at all substitution octet boundaries and a color $v_\alpha\in\mathbb{F}_3$ to the strand containing the second occurrences of $\alpha_7$ and $\alpha_2$ for each marked chord $\alpha$. For an unmarked chord, color both octets uniformly with $u$. For a marked chord $\alpha$, the color along the first octet is $u$ except between the underpasses $\alpha_2$ and $\alpha_7$, where it is $2v_\alpha-u$. Along the second octet, the colors immediately after its six underpasses are $u,v_\alpha,u,u,v_\alpha,u$ in that order. These assignments satisfy all the Fox coloring relations, and both octets begin and end with color $u$. Hence the assignments for different chords fit together.

		Since $u$ and the $b-1$ colors $v_\alpha$ can be chosen independently, we obtain at least $3^b$ distinct Fox colorings of $K_b$. On the other hand, a diagram of $K_b$ with $B$ overbridges admits at most $3^B$ Fox colorings, since the colors of the overbridges uniquely determine the colors of all remaining strands. Therefore $\vb(K_b)\geq b$, and hence $\vb(K_b)=b$.
	\end{proof}

	\section{Proof of Theorem~\ref{thm:independent-bridge-p}}\label{sec:proof-of-thm-independent-bridge-p}
	Fix $b$, $p$, and $D$ as in the statement of the theorem. We will explicitly construct a chord diagram and use Lemmas~\ref{lem:certificate-for-resolution} and~\ref{lem:chord-diagram-8d} to show that one of its resolutions represents a virtual knot with the required properties.

	\smallskip \noindent\emph{Construction of the Gauss word.}
	Let $\{\alpha_r^s\}_{1\leq r<s}$ be a family of pairwise distinct letters. For each integer $i\geq 1$, we define an $i$-tuple of words $C_i=(C_{i,1},\ldots,C_{i,i})$ recursively as follows.
	\begin{itemize}
		\item $C_{1,1}$ is the empty word.
		\item For $i\geq 2$, set $C_{i,i}=\alpha_1^i\alpha_2^i\cdots\alpha_{i-1}^i$.
		\item For $1\leq j<i$, set $C_{i,j}=C_{i-1,j}\alpha_j^i$.
	\end{itemize}
	For example,
	\begin{align*}
		&C_{2,1} = \alpha_1^2,                     &&C_{2,2} = \alpha_1^2, \\
		&C_{3,1} = \alpha_1^2\alpha_1^3,           &&C_{3,2} = \alpha_1^2\alpha_2^3,           &&C_{3,3} = \alpha_1^3\alpha_2^3, \\
		&C_{4,1} = \alpha_1^2\alpha_1^3\alpha_1^4, &&C_{4,2} = \alpha_1^2\alpha_2^3\alpha_2^4, &&C_{4,3} = \alpha_1^3\alpha_2^3\alpha_3^4, &&C_{4,4} = \alpha_1^4\alpha_2^4\alpha_3^4.
	\end{align*}
	For each $i\geq 2$, every letter $\alpha_r^s$ with $1\leq r<s\leq i$ occurs exactly twice in $C_i$, once in $C_{i,r}$ and once in $C_{i,s}$. Thus any two words in $C_i$ have exactly one letter in common.

	For positive integers $m_1,\ldots,m_{p-1}$, we define a $p$-tuple of words $(R_1,\ldots,R_p)$ as follows.
	\begin{enumerate}
		\item For each $k=1,\ldots,p-1$, take $m_k$ copies of $C_{k+1}$, renaming the letters so that different copies have disjoint alphabets.
		\item Extend each tuple to a $p$-tuple by appending empty words.
		\item Concatenate the resulting $p$-tuples componentwise in order of increasing $k$.
	\end{enumerate}

	For example, let $p=4$ and $(m_1,m_2,m_3)=(1,2,1)$. Using the letters $\alpha_r^s$, $\beta_r^s$, $\gamma_r^s$, and $\delta_r^s$ for the successive copies, we obtain
	\begin{align*}
		R_1 &= \overbrace{\alpha_1^2}^{C_{2,1}}\,
		\overbrace{\beta_1^2\beta_1^3}^{C_{3,1}}\,
		\overbrace{\gamma_1^2\gamma_1^3}^{C_{3,1}}\,
		\overbrace{\delta_1^2\delta_1^3\delta_1^4}^{C_{4,1}},
		& R_2 &= \overbrace{\alpha_1^2}^{C_{2,2}}\,
		\overbrace{\beta_1^2\beta_2^3}^{C_{3,2}}\,
		\overbrace{\gamma_1^2\gamma_2^3}^{C_{3,2}}\,
		\overbrace{\delta_1^2\delta_2^3\delta_2^4}^{C_{4,2}}, \\[4pt]
		R_3 &= \overbrace{\beta_1^3\beta_2^3}^{C_{3,3}}\,
		\overbrace{\gamma_1^3\gamma_2^3}^{C_{3,3}}\,
		\overbrace{\delta_1^3\delta_2^3\delta_3^4}^{C_{4,3}},
		& R_4 &= \overbrace{\delta_1^4\delta_2^4\delta_3^4}^{C_{4,4}}.
	\end{align*}
	The overbraces indicate the words before the letters are renamed.

	Denote the concatenation $R_1\cdots R_p$ by $R(m_1,\ldots,m_{p-1})$. It is a Gauss word, since each letter occurs exactly twice.

\begin{figure}[htbp]
		\centering
		\begin{tikzpicture}[scale=1.2,font=\footnotesize,line cap=round,line join=round]
			\draw[line width=1pt] (0,0) circle (2.15);
			\foreach \i/\j/\letter in {
				80/-31/\alpha_1^2,
				66/-47/\beta_1^2,53/-145/\beta_1^3,-58/-156/\beta_2^3,
				39/-69/\gamma_1^2,28/-167/\gamma_1^3,-82/-178/\gamma_2^3,
				15/-94/\delta_1^2,2/-191/\delta_1^3,-106/-203/\delta_2^3,
				-8/-238/\delta_1^4,-117/-249/\delta_2^4,-215/-260/\delta_3^4}{
				\draw[line width=.7pt] (\i:2.15) -- (\j:2.15);
				\foreach \angle in {\i,\j}{
					\draw[fill=black,draw=none] (\angle:2.15) circle (1.4pt);
					\draw (\angle:2.47) node {$\letter$};
				}
			}
			\foreach \angle in {90,-19.5,-131,-226.5}
			\draw[line width=1pt] (\angle:2.07) -- (\angle:2.23);
		\end{tikzpicture}
		\caption{The chord diagram $H$ for $p=4$ and $(m_1,m_2,m_3)=(1,2,1)$. The radial marks divide the circle into four arcs corresponding to the words $R_1,\ldots,R_4$.}
		\label{fig:chord-diagram-p-four}
	\end{figure}
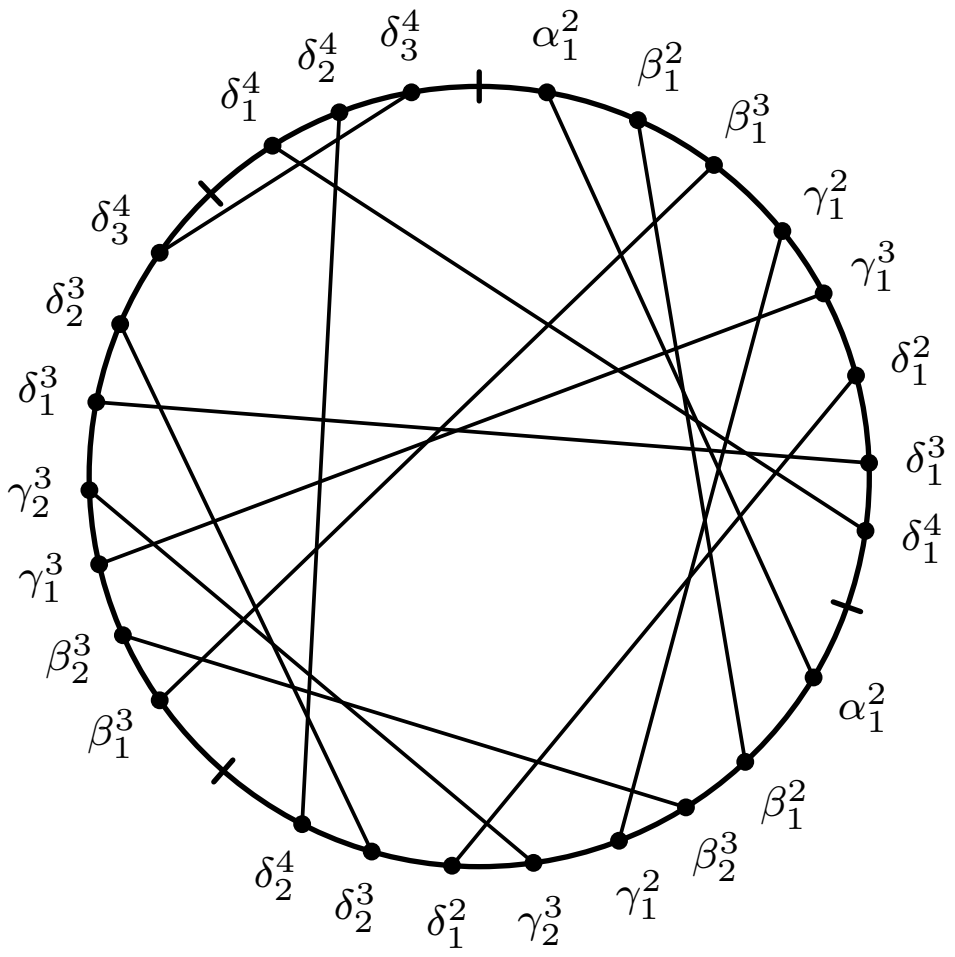

	\smallskip \noindent\emph{Construction of the chord diagram.}
	Let $H$ be the chord diagram with Gauss word $R(m_1,\ldots,m_{p-1})$ (see Fig.~\ref{fig:chord-diagram-p-four}). Since no letter occurs twice in the same $R_i$, we have $a(H)\leq p$.

	Consider an admissible $k$-coloring of $H$, where $2\leq k<p$.
	If each of the $k+1$ words in a copy of $C_{k+1}$ were monochromatic, they would have pairwise distinct colors, since any two of them share a letter. Thus in each of the $m_k$ copies of $C_{k+1}$, there is a color change inside at least one word. These changes are distinct, so $t_k(H)\geq m_k$.

	Let $G$ be the chord diagram obtained from $H$ by the substitution in the proof of Lemma~\ref{lem:chord-diagram-8d}, and let $n$ be the number of chords of $G$. By Lemmas~\ref{lem:certificate-for-resolution} and~\ref{lem:chord-diagram-8d}, every virtual knot $K$ represented by a resolution of $G$ satisfies $\crv(K)=\crv_p(K)=n$ and $\crv_k(K)-n\geq\frac{m_k-k}{2}$ for $2\leq k<p$.

	\smallskip \noindent\emph{Upper bounds for $\crv_{k+1}(K)-n$.}
	We show that for a fixed $k$ with $2\leq k<p$ and for every such $K$
	$$
	\crv_{k+1}(K)-n\leq U_k,
	$$
	where $U_k$ is a non-negative integer depending only on $m_{k+1},\ldots,m_{p-1}$. Since for $k=p-1$ we can also take $U_{p-1}=0$, we can assume that $k<p-1$.

	The resolution of $G$ is decomposed into $p$ arcs, corresponding to $R_1,\ldots,R_p$. Denote these arcs by $A_1,\dots, A_p$. Let $N$ be the total number of classical crossings lying on at least one of the arcs $A_{k+2}, \dots, A_{p}$. Since only copies of $C_{k+2},\ldots,C_p$ contribute to $R_{k+2},\ldots,R_p$, $N$ depends only on $m_{k+1},\ldots,m_{p-1}$.

	It follows from the proof of~\cite[Theorem 5]{BCMS2026MeanderDiagramsVirtualKnots} that the arc $A_{p}$ can be merged with $A_{p-1}$ by adding at most $N^2/2$ classical crossings. Since this procedure preserves all classical crossings between pairs of the arcs $A_1,\dots,A_{k+1}$, at most $N+N^2$ classical crossings lie on the remaining arcs. Repeating this procedure $p-k-1$ times yields a $(k+1)$-arc diagram of $K$, and the required bound $U_k$ follows by induction.

	\smallskip \noindent\emph{Choosing $m_1,\ldots,m_{p-1}$.}
	Since $U_k$ depends only on $m_{k+1},\ldots,m_{p-1}$, we can choose $m_{p-1},\ldots,m_1$ successively in this order by setting
	$$
	m_k=k+2(U_k+D) \quad \text{ for } 2\leq k<p
	$$
	and $m_1 = b$. For every virtual knot $K$ represented by a resolution of the resulting chord diagram $G$, we have
	$$
	\crv_k(K)-\crv_{k+1}(K)\geq\frac{m_k-k}{2}-U_k=D \qquad(2\leq k<p).
	$$
	Since $\crv_p(K)=\crv(K)$, it follows that $p$ is the least integer $k\geq 2$ for which $\crv_k(K)=\crv(K)$. Hence $\vp(K)=p$.

	Finally, $H$ has at least $m_1=b$ chords, one for each copy of $C_2$. Hence, by Lemma~\ref{lem:chord-diagram-8d}, $G$ has a resolution representing a virtual knot $K$ with $\vb(K)=b$.

	\section{Proof of Theorem~\ref{thm:p-crossing-sharp}}\label{sec:proof-of-thm-crossing-sharp}
	Let $\crv(K)=n$ and $\vp(K)=p$. If $p=2$, there is nothing to prove. Assume $p\geq 3$, and choose a $p$-arc diagram $D$ of $K$ with $n$ classical crossings. Let $G$ be its chord diagram. By the definition of $p$, we have $a(G)=p$. No chord of $G$ has consecutive endpoints, since otherwise a first Reidemeister move on the corresponding Gauss diagram would decrease the number of classical crossings (see~\cite[Section 1.3, Fig.~6]{GPV2000FiniteTypeInvariants}).

	For integers $t,k\geq 1$, set $N=1+(k+1)t$. The chord diagram $S_{t,k}$ is obtained by placing $2N$ points numbered cyclically on a circle and joining each even-numbered point to the point $2t-1$ steps further around the circle. The diagrams in Fig.~\ref{fig:t-k-geq-k} are $S_{2,1}$, $S_{2,2}$, and $S_{2,3}$. By Hagge's theorem~\cite[Theorem 2.4]{Hagge2011ArcNumbersGaussDiagrams}, $G$ contains $S_{t,p-2}$ as a subdiagram\footnote{A \emph{subdiagram} of a chord diagram is obtained by deleting some of its chords.} for some $t\geq 1$.

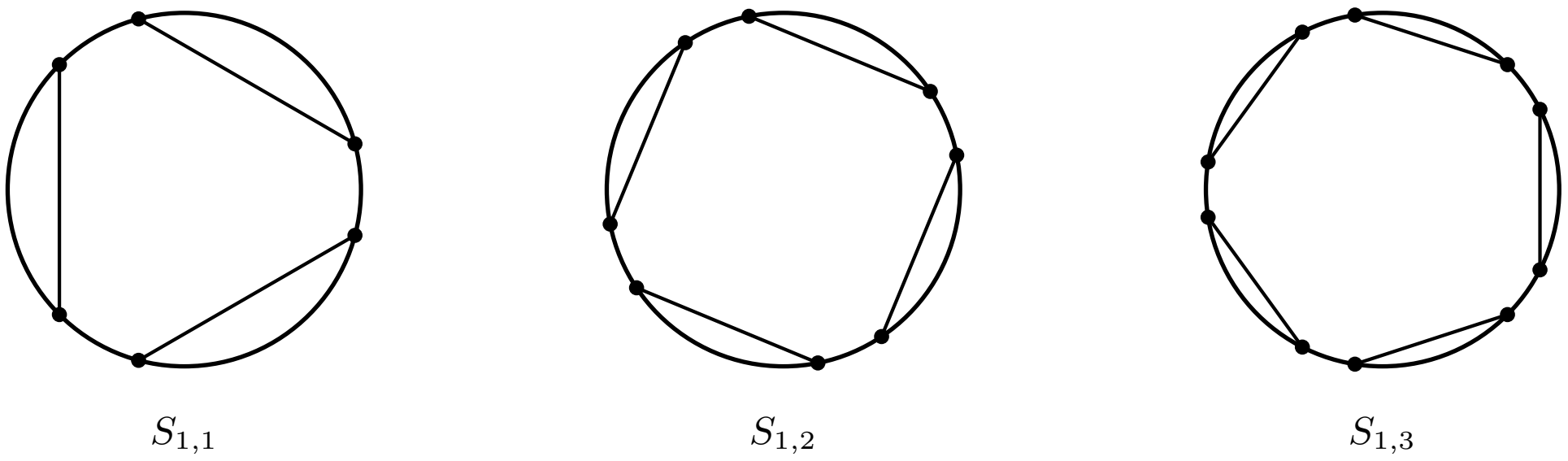
\begin{figure}[htbp]
		\centering
		\begin{tikzpicture}[font=\small,line cap=round,line join=round,scale=1.25]
			\foreach \k/\n/\x in {1/3/0,2/4/3.9,3/5/7.8}{
				\begin{scope}[xshift=\x cm]
					\draw[line width=1pt] (0,0) circle (1.15);
					\foreach \i in {1,...,\n}{
						\draw[line width=.8pt]
						({90-360*(\i-1)/\n+45/\n}:1.15) --
						({90-180*(2*\i-1)/\n-45/\n}:1.15);
						\draw[fill=black,draw=none]
						({90-360*(\i-1)/\n+45/\n}:1.15) circle (1.4pt);
						\draw[fill=black,draw=none]
						({90-180*(2*\i-1)/\n-45/\n}:1.15) circle (1.4pt);
					}
					\draw (0,-1.6) node {$S_{1,\k}$};
				\end{scope}
			}
		\end{tikzpicture}
		\caption{The diagrams $S_{1,1}$, $S_{1,2}$, and $S_{1,3}$. Each chord has consecutive endpoints.}
		\label{fig:diagram-s-1-k}
	\end{figure}

	\smallskip \noindent\emph{Case $t=1$.}
	A Gauss word of $S_{1,p-2}$ is $\alpha_1\alpha_1\alpha_2\alpha_2\cdots\alpha_p\alpha_p$ (see Fig.~\ref{fig:diagram-s-1-k}). For each $i=1,2,\dots,p$, consider the circle arc between the endpoints of $\alpha_i$ containing no other endpoint of this subdiagram. These $p$ arcs are pairwise disjoint. Since no chord of $G$ has consecutive endpoints, each of these arcs contains an endpoint of a chord outside the subdiagram. Thus
	$$
	2(n-p)\geq p,\qquad\text{and hence}\qquad n\geq\frac{3p}{2}.
	$$

	\smallskip \noindent\emph{Case $t\geq 2$.}
	The subdiagram $S_{t,p-2}$ has $1+(p-1)t$ chords. Therefore
	$$
	n\geq 1+(p-1)t\geq 2p-1\geq\frac{3p}{2}.
	$$
	In both cases $p\leq 2n/3$. Since $p$ is an integer, the theorem follows.

	\begin{remark}
		Using a theorem of Boden and Rushworth~\cite[Theorem 1]{BR2021MinimalCrossingSupportingGenus}, one can strengthen Theorem~\ref{thm:p-crossing-sharp} as follows. For each virtual knot $K$ with $g(K)\geq 1$ and $\vp(K)\geq 3$, we have
		$$
		\vp(K)\leq\min\left\{\left\lfloor\frac{2\crv(K)}{3}\right\rfloor,\left\lfloor\frac{\crv(K)+g(K)}{2}\right\rfloor\right\},
		$$
		where $g(K)$ is the supporting genus\footnote{Recall that the \emph{supporting genus} $g(K)$ of a virtual knot $K$ is the minimal genus of a closed oriented surface $\Sigma$ for which $K$ can be represented by a knot in $\Sigma\times[0,1]$.}.
	\end{remark}

	\section{Proof of Theorem~\ref{thm:shadow-resolution}}\label{sec:proof-of-thm-shadow-resolution}
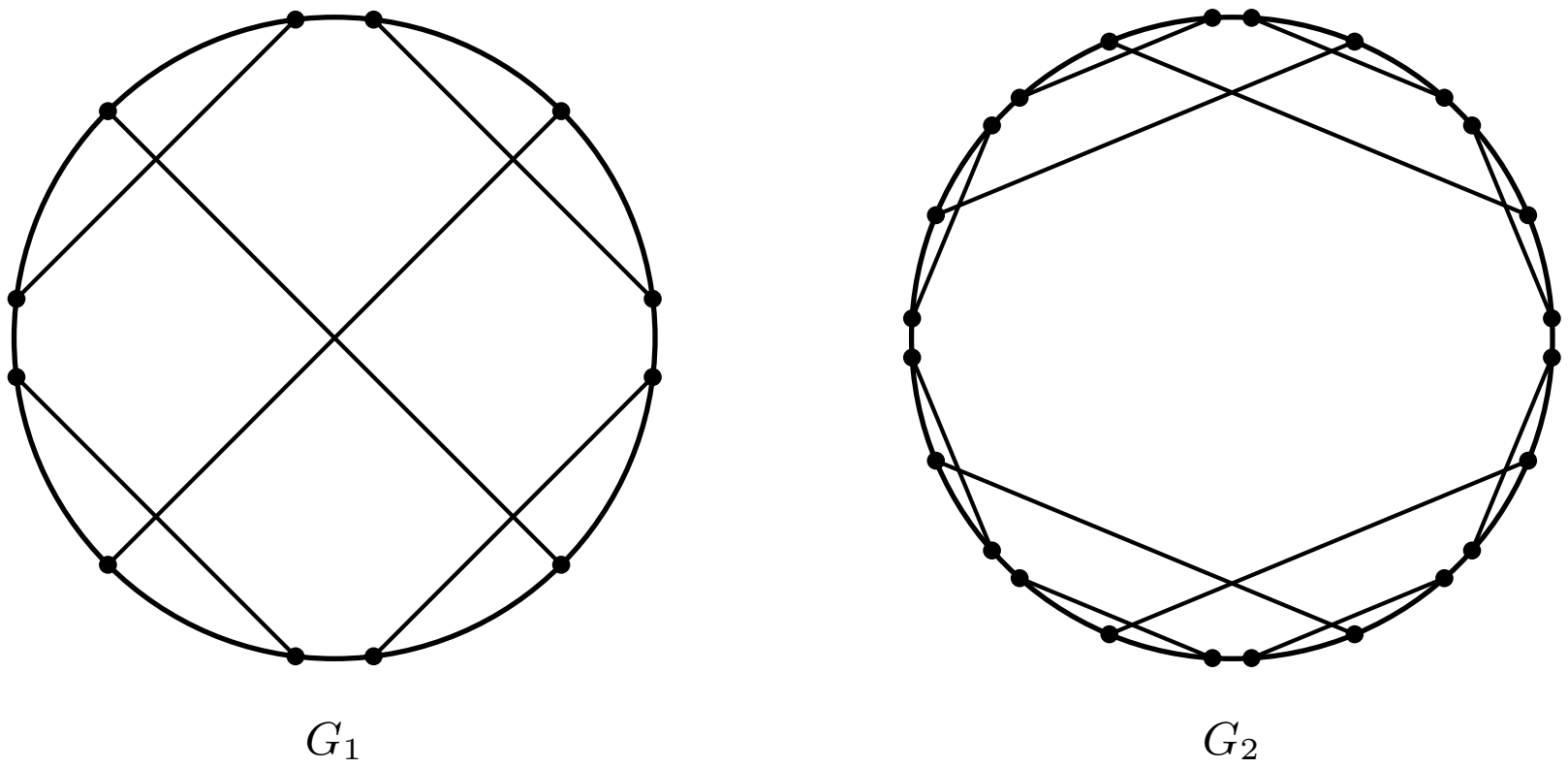
\begin{figure}[htbp]
		\centering
		\begin{tikzpicture}[font=\small,line cap=round,line join=round,scale=1.25]
			\foreach \m/\x in {1/0,2/4.9}{
				\begin{scope}[xshift=\x cm]
					\draw[line width=1pt] (0,0) circle (1.75);
					\foreach \i in {1,...,\m}{
						\begin{scope}[rotate={90-360*(\i-1)/\m}]
							\foreach \a/\b in {135/-45,45/-135}
							\draw[line width=.8pt] ({\a/\m}:1.75) -- ({\b/\m}:1.75);
							\foreach \a in {135,45,-45,-135}{
								\draw[line width=.8pt] ({(\a+38)/\m}:1.75) -- ({(\a-38)/\m}:1.75);
								\foreach \j in {-38,0,38}
								\draw[fill=black,draw=none] ({(\a+\j)/\m}:1.75) circle (1.4pt);
							}
						\end{scope}
					}
					\draw (0,-2.2) node {$G_{\m}$};
				\end{scope}
			}
		\end{tikzpicture}
		\caption{The chord diagrams $G_1$ and $G_2$.}
		\label{fig:diagrams-g-m}
	\end{figure}

	For an integer $m\geq 1$, let $G_m$ be the chord diagram with Gauss word $U_1\cdots U_m$, where
	$$
	U_i=a_i x_i a_i\,b_i y_i b_i\,c_i x_i c_i\,d_i y_i d_i \qquad (1\leq i\leq m),
	$$
	and all $6m$ letters $a_i,b_i,c_i,d_i,x_i,y_i$ are distinct. Thus $G_m$ has $6m$ chords (see the examples in Fig.~\ref{fig:diagrams-g-m}).

	\smallskip \noindent\emph{Crossing number and curliness.}
	To find $a(G_m)$, place a point on the circle near each endpoint of the chords corresponding to $x_i$ and $y_i$ for each $1\leq i \leq m$. These points divide the circle into arcs, none of which contains both endpoints of the same chord. On the other hand, for each $1\leq i \leq m$, consider the four subwords $a_i x_i a_i$, $b_i y_i b_i$, $c_i x_i c_i$, and $d_i y_i d_i$. Each requires a cut between its first and last letters. The corresponding $4m$ open arcs are pairwise disjoint. Thus $a(G_m)=4m$.

	Since $G_m$ is irreducibly odd, it follows from Lemma~\ref{lem:certificate-for-resolution} that every resolution of $G_m$ represents a virtual knot $K$ with
	$$
	\crv(K)=6m,\qquad \vp(K)=4m.
	$$

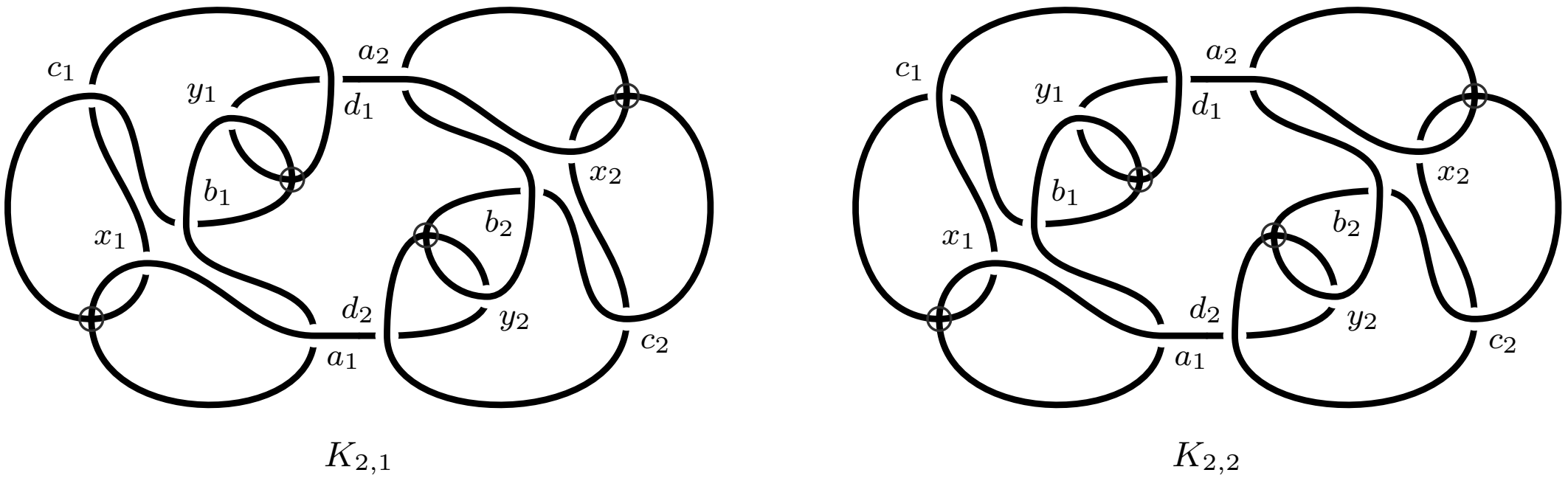
\begin{figure}[htbp]
		\centering
		\begin{tikzpicture}[x=1mm,y=1mm,line width=1.65pt,line cap=round,line join=round]
			\foreach \b/\shift in {1/0,2/76}{
				\begin{scope}[xshift=\shift mm]
					\foreach \i/\x/\angle in {1/-14/0,2/14/180}{
						\begin{scope}[xshift=\x mm,rotate=\angle,even odd rule]
							\begin{scope}
								\clip (-18,-20) rectangle (15,20)
								\foreach \p in {(-1.5,-1.5),(2.5,8),(11.5,11.5)}{\p circle[radius=1.05mm]};
								\ifnum\i<\b\relax
								\clip (-18,-20) rectangle (15,20) (-10,10) circle[radius=1.05mm];
								\fi
								\draw (14,-11.5) -- (10,-11.5)
								.. controls (4,-11.5) and (1,-5) .. (-5,-5)
								.. controls (-7.75,-5) and (-10,-7.25) .. (-10,-10);
								\draw (8,2.5)
								.. controls (8,0) and (3.8,-1.5) .. (-1.5,-1.5)
								.. controls (-7.5,-1.5) and (-4,10) .. (-10,10)
								.. controls (-20,10) and (-20,-10) .. (-10,-10);
								\draw (8,2.5)
								.. controls (5,2.5) and (2.5,5) .. (2.5,8)
								.. controls (2.5,10.25) and (6.5,11.5) .. (11.5,11.5) -- (14,11.5);
							\end{scope}
							\begin{scope}
								\clip (-18,-20) rectangle (15,20)
								\foreach \p in {(10,-11.5),(-5,-5)}{\p circle[radius=1.05mm]};
								\ifnum\i<\b\relax\else
								\clip (-18,-20) rectangle (15,20) (-10,10) circle[radius=1.05mm];
								\fi
								\draw (-10,-10)
								.. controls (-10,-20) and (10,-20) .. (10,-11.5)
								.. controls (10,-5.5) and (-1.5,-7.5) .. (-1.5,-1.5)
								.. controls (-1.5,3.8) and (0,8) .. (2.5,8)
								.. controls (5.5,8) and (8,5.5) .. (8,2.5);
								\draw (-10,-10)
								.. controls (-7.25,-10) and (-5,-7.75) .. (-5,-5)
								.. controls (-5,1) and (-10,4) .. (-10,10)
								.. controls (-10,20) and (11.5,20) .. (11.5,11.5)
								.. controls (11.5,6.5) and (10.25,2.5) .. (8,2.5);
							\end{scope}
							\foreach \p in {(-10,-10),(8,2.5)}
							\draw[black!82,line width=.65pt] \p circle[radius=1.05mm];
							\foreach \letter/\u/\v in {
								a/12.6/-13.7,b/1.4/1.4,c/-12.6/12.2,
								d/14.1/9.1,x/-8.2/-2.9,y/0/10.2}
							\node[font=\footnotesize,inner sep=0pt] at (\u,\v) {$\letter_{\i}$};
						\end{scope}
					}
					\node[font=\small] at (0,-22.5) {$K_{2,\b}$};
				\end{scope}
			}
		\end{tikzpicture}
		\caption{Two resolutions $J_{2,1}$ and $J_{2,2}$ of $G_2$ represent the virtual knots $K_{2,1}$ and $K_{2,2}$, respectively.}
		\label{fig:resolution-g-m}
	\end{figure}

	\smallskip \noindent\emph{Virtual bridge index.}
	For $1\leq b\leq m+1$, consider the following resolution $J_{m, b}$ of $G_m$. Reading \(U_1\cdots U_m\) in the displayed order, let the first occurrence of each letter be an overpass, except for the letters $c_i$, $1\leq i<b$, whose second occurrences are overpasses (see the examples in Fig.~\ref{fig:resolution-g-m}). Denote by $K_{m,b}$ the virtual knot represented by $J_{m,b}$.

	As in the proof of Lemma~\ref{lem:chord-diagram-8d}, we use the marking moves to obtain an upper bound on $\vb(K_{m,b})$ and Fox 3-colorings for a lower bound. Mark the strand containing the first occurrence of $a_1$ and, for each $1\leq i<b$, the strand containing the second occurrence of $c_i$. Traversing the diagram from the overstrand passing through $a_1$ shows that all strands can be marked successively. Since precisely $b$ strands were marked initially, we have $\vb(K_{m,b})\leq b$.

	For each $1\leq i<b$, consider the four consecutive underpasses corresponding to $c_i,x_i,y_i,d_i$. Color the three strands between them by $1,-1,1$, respectively, and all other strands by $0$. This gives a Fox coloring over $\mathbb{F}_3$, since at each of these four crossings all three colors are distinct and all other crossings are monochromatic.

	These $b-1$ colorings have pairwise disjoint supports, and the strand containing the first occurrence of $a_1$ is colored with $0$. Thus, together with the constant coloring $1$, they are linearly independent. Hence $K_{m,b}$ admits at least $3^b$ Fox colorings. This implies $\vb(K_{m,b})\geq b$, and hence $\vb(K_{m,b})=b$.

	Both the marking procedure and the Fox colorings described above are independent of the crossing signs. Thus, we may fix any surface shadow $J_m$ with chord diagram $G_m$ and obtain the required resolutions $J_{m,b}$ of this shadow for all $1\le b\le m+1$. This completes the proof of Theorem~\ref{thm:shadow-resolution}.

	\begin{remark}
		Let $D$ be a diagram of $K_{m,b}$ with $N$ classical crossings and $B$ overbridges. Cutting at each transition between overpasses and underpasses gives a $2B$-arc diagram. Since $t_{2B}(G_m)\geq a(G_m)=4m$, Lemma~\ref{lem:certificate-for-resolution} gives
		$$
		N\geq\crv_{2B}(K_{m,b})\geq 6m+(2m-B)=8m-B.
		$$
		Thus every crossing-minimal diagram of $K_{m,b}$ has at least $2m$ overbridges, while every diagram with $b$ overbridges has at least $8m-b$ classical crossings.
	\end{remark}

	\section{Further remarks and questions}\label{sec:further-questions}
	By Theorem~\ref{thm:independent-bridge-p}, all consecutive differences $\crv_k(K)-\crv_{k+1}(K)$, $2\leq k<\vp(K)$, can be made arbitrarily large simultaneously. At the other extreme, the following question remains open.

	\begin{question}
		Can the curliness of a virtual knot $K$ be arbitrarily large if $\crv_2(K)=\crv(K)+1$?
	\end{question}

	It would be interesting to understand how the curliness is related to other complexity measures of virtual knots, such as the virtual braid index, the virtual crossing number, and the supporting genus.

	\begin{question}\label{quest:triples}
		For each triple of integers $(b,g,p)$ with $b\geq 1$, $g\geq 1$, and $p\geq 2$, does there exist a virtual knot $K$ such that
		$$
		\vb(K)=b,\qquad g(K)=g,\qquad \vp(K)=p?
		$$
	\end{question}

	\begin{remark}
		The constructions of the present paper also allow us to prescribe the supporting genus within certain ranges. In fact, Theorem~\ref{thm:shadow-resolution} can be strengthened as follows: for each integer $2m\leq g\leq 3m$, one can choose the shadow $J_m$ so that $g(K_{m,b})=g$ for all $1\leq b\leq m+1$. Moreover, the construction in the proof of Lemma~\ref{lem:chord-diagram-8d} allows one to realize any triple $(b,g,p)$ as $(\vb(K),g(K),\vp(K))$ for some virtual knot $K$ whenever $b\geq 1$, $p\geq 2$, and $g\geq\max\{p+1,2b-p-1\}$.  The idea is to control the genus of the Carter surface by suitably choosing the local cyclic orders at the double points and keeping track of the boundary components of regular neighborhoods as the blocks are joined. The argument is somewhat lengthy and gives only a partial answer to Question~\ref{quest:triples}, so we omit the details.
	\end{remark}

	For virtual knots of fixed curliness, the 2-arc crossing number grows at most polynomially in the crossing number (see~\cite[Theorem 5]{BCMS2026MeanderDiagramsVirtualKnots}). When curliness is unrestricted, we expect an exponential upper bound.

	\begin{question}
		For integers $b\geq 1$ and $g \geq 0$, define
		$$
		\lambda_b=\limsup_{\substack{\crv(K)\to\infty\\ \vb(K)=b}}\bigl(\crv_2(K)\bigr)^{1/\crv(K)}, \qquad \mu_g=\limsup_{\substack{\crv(K)\to\infty\\ g(K)=g}}\bigl(\crv_2(K)\bigr)^{1/\crv(K)}.
		$$
		What are the values of $\lambda_b$ and $\mu_g$? Does $\lambda_b$ depend on $b$?  Does $\mu_g$ depend on $g$?
	\end{question}

	Since knots with supporting genus zero are classical, from~\cite[Theorem 4]{BCMS2026MeanderDiagramsVirtualKnots} and~\cite[Theorem 1]{Belousov2026ComplexityMeanderLikeDiagrams} it follows that
	$$
	\mu_0 \leq  \sqrt[9]{53\frac{7}{8}} \approx 1.557.
	$$

\end{document}